\documentclass[11pt]{amsart}
\usepackage{amsmath,amssymb,amsthm,geometry,hyperref}
\newtheorem{theorem}{Theorem}[section]
\newtheorem{lemma}[theorem]{Lemma}
\newtheorem{corollary}[theorem]{Corollary}
\theoremstyle{definition}\newtheorem{example}[theorem]{Example}
\newtheorem{definition}[theorem]{Definition}
\theoremstyle{remark}
\newcommand{\aI}{\mathfrak a}\newcommand{\J}{\mathcal J}\newcommand{\N}{\mathbb N}\newcommand{\Z}{\mathbb Z}\newcommand{\Q}{\mathbb Q}\newcommand{\R}{\mathbb R}\newcommand{\lce}{\operatorname{lce}}\newcommand{\lct}{\operatorname{lct}}\newcommand{\fpt}{\operatorname{fpt}}\newcommand{\crit}{\operatorname{crit}}
\newcommand{\one}{\mathbf 1}
\title{Arithmetic Uniformity of Generalized Frobenius Powers}
\author{Nguyen Thi Thanh Tam}
\address[Nguyen Thi Thanh Tam]{Hung Vuong University, Nong Trang Ward, Phu Tho, Vietnam}
\email{nguyenthithanhtam@hvu.edu.vn}
\email{thanhtamnguyenhv@gmail.com}
\begin{document}
\begin{abstract}
We establish arithmetic uniformity for generalized Frobenius powers of arbitrary monomial ideals, answering the uniformity part of a question of Hern\'andez, Teixeira and Witt. An explicit modulus obtained from the minors of the augmented exponent matrix controls all Frobenius levels. On each residue class the entire jumping filtration stabilizes in combinatorial type, and its jumps are rational functions of the characteristic. A finite graph measures the exact order of the defect from the Newton polyhedron bound and decides equality of fractional filtrations. We describe the density of primes at which a prescribed monomial membership threshold is one. The underlying digit theorem holds in arbitrary integer bases. A substitution theorem for homogeneous regular sequences with an $F$-pure zero fiber transfers these results to nonmonomial ideals and to hypersurfaces with affinely independent support. Finally, generic principalization reduces the general comparison question to a single hypersurface.
\end{abstract}
\maketitle
\section{Introduction}
Multiplier ideals of monomial ideals are determined by their Newton polyhedra \cite{How}. Generalized Frobenius powers retain additional arithmetic information: multiplicities of generators must add without carries in base $p$. Thus even ideals with the same Newton polyhedron may have different fractional Frobenius powers. For example, $(x^2y,y^2z,z^2x)$ has least critical exponent one when $p\equiv1\pmod3$, and $1-1/p$ otherwise. Adjoining $xyz$ leaves its Newton polyhedron unchanged but makes the least critical exponent one at every prime.

Hern\'andez, Teixeira and Witt asked whether the Frobenius powers of the reductions of a monomial ideal vary uniformly with $p$ modulo some fixed integer \cite[Question~4]{HTW}, and whether they agree with the reductions of multiplier ideals at infinitely many primes \cite[Question~2]{HTW}; for powers of the maximal ideal and diagonal ideals such uniformity was established in \cite{HTWb}, where the comparison was also proved for diagonal hypersurfaces at all sufficiently large primes $p\equiv1\pmod d$ \cite[Theorem~6.4]{HTWb}. Francisco, Mastroeni, Mermin and Schweig \cite{FMMS} developed a digit algorithm at a fixed prime, in which remainders are capped so that only finitely many states occur \cite[Lemma~3.4]{FMMS}; the cap there depends on $p$. Our starting point is that the capped remainder states can be placed in a box independent of the base. The weights of the resulting edges are parametric integer optima. A translation by an integral multiple of a rational vertex gives an explicit common period, without appealing to general results on parametric integer programming.
Numbered references to \cite{HTW} and \cite{FMMS} are to the arXiv versions listed in the bibliography.

Let $\aI=(y^{A_1},\ldots,y^{A_b})$ be a nonzero proper monomial ideal in $\Q[y_1,\ldots,y_h]$, and let $A$ be the $h\times b$ matrix with columns $A_j$. Omit unused variables, put $B_i=\max_j A_{ij}$, $H=\prod_i B_i$, and let $D$ be the least common multiple of the absolute values of the nonzero minors, of all orders, of $\widehat A=\binom{A}{\one^T}$. Write $\mathcal B=\prod_i\{0,\ldots,B_i-1\}$. The notation of Section~\ref{sec:prelim} is used throughout.
\begin{theorem}[Uniformity]\label{main}
On each invertible residue class modulo $D$, for all sufficiently large primes $p$, there are rational functions $\lambda_u(p)$, $u\in\mathcal B$, such that
\[\aI_p^{[t]}=(y^u:t<\lambda_u(p)),\qquad 0\le t<1.\]
Their denominators may be chosen as $p^a(p^\ell-1)$ with $a+\ell\le H$. The ordered chain of ideals occurring on this interval is eventually constant on the class. For every fixed proper ideal $J$ in the local ring at the origin with $\aI\subseteq\sqrt J$, the critical exponent $\crit^{J_p}(\aI_p)$ is eventually rational in $p$ and $\mu^{J_p}_{\aI_p}(p^e)$ is polynomial in $p$ of degree $e$, with a lower bound on $p$ independent of $e$. Moreover, for every prime $p\equiv1\pmod D$,
\[\aI_p^{[t]}=\J(\aI^t)_p\quad(0<t<1).\]
\end{theorem}
The first assertions answer the uniformity part of \cite[Question~4]{HTW}. For the last assertion, the existence of \emph{some} arithmetic progression of primes on which the comparison holds is not new: Shibuta \cite[Theorem~1.1]{Shi} proved the comparison of test and multiplier ideals for polynomials with affinely independent support, extending the diagonal case \cite[Theorem~6.4]{HTWb}, and applying his theorem to $G=\sum_j w_jy^{A_j}$ together with the principalization theorem \cite[Theorem~5.3]{HTW} gives such a progression for $\aI$. Our contribution here is an explicit modulus $D$, valid at every prime $p\equiv1\pmod D$, and a direct combinatorial proof. The description of the remaining residue classes, the order of the defect from the Newton bound, and the transfer to regular sequences with $F$-pure zero fiber are not covered by \cite{Shi}.

The remaining results concern the order of the defect from the Newton bound (Theorem~\ref{defect}), finite recognition of equal filtrations (Theorem~\ref{recog}), which gives a finite test for \cite[Question~4.4]{FMMS}, and arithmetic densities (Theorem~\ref{density}); the description of primes with $\lce(\aI_p)=1$ in Section~\ref{sec:recog} addresses \cite[Question~4.5]{FMMS} for $p\gg0$. The substitution theorem in Section~\ref{sec:sub} gives a geometric extension. It applies even when the zero fiber is singular (Example~\ref{ex:sing}). These results yield cases of the threshold comparison conjecture of Musta\c{t}\u{a}, Takagi and Watanabe \cite{MTW}, but do not settle it in general.

\section{Preliminaries}\label{sec:prelim}
Let $R$ be an $F$-finite regular domain of characteristic $p>0$ and $q=p^e$. For an ideal $\mathfrak b$, $\mathfrak b^{[q]}$ is the ideal generated by $q$th powers of its elements (for the asymptotic behavior of these ideals, which can be far from linear in $q$, see \cite{TT-HK,TT-reg}), and $\mathfrak b^{[1/q]}$ is the smallest ideal $\mathfrak c$ with $\mathfrak b\subseteq\mathfrak c^{[q]}$ \cite{BMS08}. If $R=k[y_1,\ldots,y_h]$ with $k$ perfect, write $f=\sum_{0\le\alpha_i<q}f_\alpha^qy^\alpha$; then $\mathfrak b^{[1/q]}$ is generated by the $f_\alpha$ for $f$ in a generating set of $\mathfrak b$.

\begin{definition}[\cite{HTW}]
Let $\aI\subseteq R$ be an ideal. For an integer $k=k_0+k_1p+\cdots+k_sp^s$ with $0\le k_i<p$, put $\aI^{[k]}=\aI^{k_0}(\aI^{k_1})^{[p]}\cdots(\aI^{k_s})^{[p^s]}$; if $\aI=(h_1,\ldots,h_l)$, then $\aI^{[k]}$ is generated by the products $h^s$ with $\binom{k}{s}\not\equiv0\pmod p$ \cite[Proposition~3.5]{HTW}. For $k\in\N$ put $\aI^{[k/q]}=(\aI^{[k]})^{[1/q]}$; this depends only on $k/q$. For real $t\ge0$, the ideals $\aI^{[\lceil tp^e\rceil/p^e]}$ form an ascending chain in $e$, and $\aI^{[t]}$ denotes its stable value. The ideals $\aI^{[t]}$ are nonincreasing and right continuous in $t$.
\end{definition}

Directly from the definition, if $p>m$ then
\begin{equation}\label{intpart}
\aI^{[mq+l]}=(\aI^m)^{[q]}\,\aI^{[l]}\qquad(0\le l<q),
\end{equation}
which we call the integer-part formula. For a proper ideal $J$ with $\aI\subseteq\sqrt J$, put $\mu^J_\aI(q)=\max\{k:\aI^{[k]}\not\subseteq J^{[q]}\}$ and $\crit^J(\aI)=\lim_e\mu^J_\aI(p^e)/p^e$; then $\mu^J_\aI(q)=\lceil q\crit^J(\aI)\rceil-1$ \cite[Proposition~4.3]{HTW}. The numbers $\crit^J(\aI)$ are the critical exponents of $\aI$, and $\lce(\aI)=\min\{t>0:\aI^{[t]}\ne R\}$ is the least critical exponent \cite[Definition~4.13]{HTW}.

The test ideal is $\tau(\aI^t)=(\aI^{\lceil tq\rceil})^{[1/q]}$ for $q\gg0$, and $\fpt(f)=\min\{t>0:\tau(f^t)\ne R\}$ is the $F$-pure threshold \cite{TW04}, \cite{BMS08}; see \cite{TW-survey} for a survey of $F$-singularities and their relation to singularities in characteristic zero. For principal ideals, $(g)^{[t]}=\tau(g^t)$ \cite{HTW}, \cite[Section~2]{HTWb} and $\tau(g^{m+t})=g^m\tau(g^t)$ for $m\in\N$ \cite{BMS08}; we refer to the latter as the principal integer-part formula.

Over $\Q$, $\J(\aI^t)$ denotes the multiplier ideal \cite{Laz}, $\lct$ the log canonical threshold and $\lct_0$ its value at the origin. For a monomial ideal, Howald's formula \cite{How} gives
$\J(\aI^t)=(y^u:u+\one\in\operatorname{Int}(tP(\aI)))$, where $P(\aI)=\operatorname{conv}(A_j)+\R_{\ge0}^h$. For an object defined over $\Q$ (or over $\Z$ after inverting finitely many integers), the subscript $p$ denotes reduction modulo $p$. For a fixed exponent $t$, $\tau(\aI_p^t)=\J(\aI^t)_p$ for all $p\gg0$ depending on $t$ \cite{HY}; this refines the correspondence between $F$-pure and log canonical singularities \cite{HW02}.

\section{Digit graphs in arbitrary bases}
For an integer $n\ge2$ and $\one\le r\le B=(B_1,\ldots,B_h)$, let $L_e(r;n)$ be the maximum of $|d|$ over vectors $d\in\N^b$ satisfying $Ad<n^er$ whose base-$n$ digits add without carries; equivalently $d=\sum_{j=1}^e n^{e-j}a_j$ with digits $a_j\in\N^b$, $|a_j|\le n-1$. In particular $|d|<n^e$. Here $|v|=\sum_jv_j$ and inequalities of vectors are coordinatewise.

The digit graph has vertices $\one\le r\le B$ and edges
\[r\longrightarrow s=\min(B,nr-Aa),\qquad a\in\N^b,\quad |a|\le n-1,\quad nr-Aa>0.\]
Give an edge the maximum possible label $w_n(r,s)=|a|$. Reading digits from the most significant end gives exactly the feasible vectors defining $L_e$. Indeed, a remainder in row $i$ at least $B_i$ stays at least $B_i$ under every subsequent digit, so capping does not change feasibility. An infinite path $r=r_0\to r_1\to\cdots$ with labels $w_1,w_2,\ldots$ has \emph{value} $\sum_{j\ge1}w_jn^{-j}\le1$.
\begin{lemma}\label{bell}
Let $\Lambda_n(r)$ be the maximum value of an infinite path from $r$. Then
\[L_e(r;n)=\lceil n^e\Lambda_n(r)\rceil-1,\qquad n\Lambda_n(r)=\max_{r\to s}(w_n(r,s)+\Lambda_n(s)).\]
A maximizing path can be chosen with preperiod plus period at most $H$.
\end{lemma}
\begin{proof}
The path space is compact, so the maximum exists. Every state has a continuation of positive value: zero digits eventually reach $B$, where a positive digit is allowed. A path of length $e$ with label sum $\sum_jw_jn^{e-j}=L$ therefore extends to an infinite path of value strictly greater than $L/n^e$, while every tail has value at most one. Applying this to an optimal prefix and to the prefix of an optimal path gives $L_e<n^e\Lambda_n\le L_e+1$, which is the first identity. The first digit gives the displayed recurrence. Choose a maximizing outgoing edge at each state. Iterating this choice gives the optimal value, since after $e$ steps the unaccounted tail contributes at most $n^{-e}$. The first repeated state determines a cycle, and there are at most $H$ states.
\end{proof}
\begin{lemma}\label{aff}
On every residue class modulo $D$, each edge is eventually absent or has an eventually affine weight in $n$.
\end{lemma}
\begin{proof}
For fixed $r,s$ the integer program is $a\ge0$, $|a|\le n-1$, with $(Aa)_i=nr_i-s_i$ if $s_i<B_i$, and $(Aa)_i\le nr_i-B_i$ otherwise. Divide by $n$ and take the limiting polytope, with right sides $r_i$ and weight bound one. If it is empty, compactness gives eventual infeasibility. Otherwise choose a vertex $v$ maximizing weight $\eta=|v|$. Cramer's rule gives $Dv\in\Z^b$. Translation by $Dv$ sends feasible vectors at $n$ to feasible vectors at $n+D$. The real optimum is at most $n\eta+O(1)$: each vertex is affine in $n$ from one of finitely many active systems, and any system occurring at arbitrarily large $n$ has leading vector in the limiting polytope. Hence, along the class, the integer program is either infeasible for all large $n$ or feasible from some $n$ on, and in the latter case the integer optimum minus $n\eta$ is nondecreasing, bounded above, and lies in $D^{-1}\Z$. It stabilizes.
\end{proof}
\begin{theorem}[Integer-base uniformity]\label{base}
On every residue class modulo $D$, for all sufficiently large integers $n$, the functions $\Lambda_n(r)$ are rational in $n$, with denominator $n^a(n^\ell-1)$, $a+\ell\le H$. For every nonempty fixed set of starting states $T$, $\max_{r\in T}L_e(r;n)$ is polynomial of degree $e$ in $n$ on that class, with a common starting bound for all $e$. The ordering of all the values $\Lambda_n(r)$, including ties, stabilizes.
\end{theorem}
\begin{proof}
By Lemma \ref{aff} the graph and affine weights stabilize. Each stationary choice of edges gives a rational value by Lemma \ref{bell} and a geometric series. There are finitely many choices; comparisons of rational functions stabilize. For finite prefixes, retain all destinations with the largest label from the current set of states. This greedy procedure gives the lexicographically largest digit word, and all label comparisons stabilize at one bound independent of the length. Its value is $\sum_{j=1}^e w_j(n)n^{e-j}$ with affine $w_j$. The first digit is at least $\lfloor(n-1)/\max_iB_i\rfloor$, so its slope is positive. The degree is exactly $e$.
\end{proof}
\section{Frobenius powers and the Newton bound}
For $q=p^e$ and $0\le l<q$, the root $(\aI_p^{[l]})^{[1/q]}$ is generated by $y^{\lfloor Ad/q\rfloor}$ for carry-free vectors $d$ of weight $l$. This follows by distributing each digit of $l$ among the generators and using the monomial Frobenius basis. All minimal exponents lie in $\mathcal B$. Since $y^{\lfloor Ad/q\rfloor}$ divides $y^u$ exactly when $Ad<q(u+\one)$, the set of $l$ with $y^u\in(\aI_p^{[l]})^{[1/q]}$ is $\{0,\ldots,L_e(u+\one;p)\}$. Consequently $y^u$ belongs to $\aI_p^{[t]}$ precisely when $t<\Lambda_p(u+\one)$, by Lemma \ref{bell} and right continuity; equivalently, $\Lambda_p(u+\one)$ is the critical exponent of $\aI_p$ with respect to $(y_1^{u_1+1},\ldots,y_h^{u_h+1})$ \cite[Proposition~2.5]{HTWb}.

For a fixed $J$ as in Theorem \ref{main}, put $m=\max\{j:\aI^j\not\subseteq J\}$. For large $p>m+1$, faithful flatness of Frobenius and the integer-part formula \eqref{intpart} give
\[\mu^{J_p}_{\aI_p}(q)=mq+\max_{u\in\mathcal B,\ \aI^m y^u\not\subseteq J}L_e(u+\one;p).\]
The finitely many membership tests specialize at all sufficiently large primes: localized membership is tested by whether a colon ideal contains an element nonzero at the origin, and the colon computation by Gr\"obner bases specializes after inverting finitely many integers. The index set contains zero. Theorem \ref{base} proves the count and critical exponent assertions. Stable ordering of the finitely many rational functions gives the stable chain of ideals, including the number of distinct jumps.

Put $\Gamma(r)=\max\{|v|:v\ge0,\ |v|\le1,\ Av\le r\}$. Always $\Lambda_n(r)\le\Gamma(r)$. If $n\equiv1\pmod D$, choose an optimal vertex $v$ and repeat the integral digit $(n-1)v$. This gives equality. For $0<t<1$, $t<\Gamma(u+\one)$ is equivalent to $u+\one\in\operatorname{Int}(tP(\aI))$: scale a feasible vector slightly up or down to obtain the strict inequalities. Capping $u+\one$ at $B$ does not change $\Gamma$. Howald's formula proves the remaining assertion of Theorem \ref{main}. In particular $\lce(\aI_p)=\min(1,\lct_0(\aI))$ for every prime $p\equiv1\pmod D$.
\begin{theorem}[Order of the defect]\label{defect}
Define $\delta_n(r,s)=n\Gamma(r)-w_n(r,s)-\Gamma(s)$. Equality $\Lambda_n(r)=\Gamma(r)$ holds precisely when a cycle is reachable from $r$ along edges of defect zero. Otherwise let $k$ be the maximum length of a zero-defect path from $r$. Then $k<H$ and
\[\frac1{Dn^{k+1}}\le\Gamma(r)-\Lambda_n(r)\le\frac{b+1}{n^{k+1}}.\]
On each residue class modulo $D$, either equality holds eventually, or $k$ is eventually constant and the defect is $cn^{-k-1}+O(n^{-k-2})$ for a positive rational $c$.
\end{theorem}
\begin{proof}
For an optimal digit $a$ and an optimizer $v$ at $s$, $(a+v)/n$ is feasible at $r$. Thus defects are nonnegative and positive ones are at least $1/D$. Along a path the difference from $\Gamma(r)$ telescopes to $\sum_{i\ge1}n^{-i}\delta_n(r_{i-1},r_i)$. Apply this to a maximizing path. A zero-defect infinite path exists exactly when a zero-defect cycle is reachable. Otherwise the first positive summand gives the lower bound. At any state the digit $\lfloor(n-1)v\rfloor$ for an optimizer $v$ is feasible and has weight at least $(n-1)\Gamma-b$. Hence the defect in value is at most $(b+1)/n$. Following a longest zero-defect prefix proves the upper bound. Lemma \ref{aff} makes the zero-defect graph eventually constant, and expansion of the rational value at infinity proves the last assertion.
\end{proof}
\begin{example}
For $(x^2,xy^5)$ and $p=10m+3$, the maximal first digit is $(4m+1,2m)$, leading from $(1,1)$ to $(1,3)$. The maximal second digit $(2m,6m+1)$ leads to $(2,4)$, from which the value is one. Indeed at $(1,s)$, $s=1,3$, the maximal weight is $\lfloor(p-1+\lfloor(ps-1)/5\rfloor)/2\rfloor$. The first maximizing digit is unique, and the displayed second digit attains the maximum and the largest possible tail. Thus $\lce=3/5-2/(5p^2)$. The first edge has defect zero and the second has defect $2/5$.
\end{example}
\section{Finite recognition and arithmetic densities}\label{sec:recog}
\begin{theorem}\label{recog}
Fix a prime $p$ and two monomial ideals $I,J$, and let $M=H_I+H_J$. Then $I_p^{[t]}=J_p^{[t]}$ for all $0\le t<1$ if and only if the counts $L_M(\,\cdot\,;p)$ for $I$ and for $J$ agree at every starting state $u+\one$, $u$ in the common box with row bounds $\max(1,B_i^I,B_i^J)$, each starting state capped on the rows used by the respective ideal. As $p$ varies, the answer is eventually constant on each invertible class modulo $\operatorname{lcm}(D_I,D_J)$.
\end{theorem}
\begin{proof}
Equality of filtrations is equivalent to equality of membership thresholds in the common box. For a maximizing stationary path its digit generating series has denominator $1-z^\ell$ and numerator of degree at most $a+\ell-1$. Equality of $L_M$ gives equality of the first $M$ digits by Lemma \ref{bell} (all tails are positive). The difference of the two series has numerator of degree at most $M-1$ over the product denominator. Its first $M$ coefficients vanish, so the series agree. The converse follows from Lemma \ref{bell}; eventual constancy follows from Theorem \ref{base}.
\end{proof}
Theorem~\ref{recog} reduces \cite[Question~4.4]{FMMS} at a fixed prime to finitely many integer programs, and Theorem~\ref{base} shows that the answer depends only on the class of $p$ for $p\gg0$.
\begin{theorem}[Full membership thresholds]\label{density}
For every state $r$, let $C_r$ be the set of invertible classes modulo $D$ on which the eventual graph of edges of weight $n-1$ has a cycle reachable from $r$. Then $\Lambda_p(r)=1$ at all sufficiently large primes precisely in these classes, and the relative natural density is $|C_r|/\varphi(D)$. More generally, the same assertion holds for simultaneous equality to the Newton bound at any prescribed set of states, using the intersection of their eventual tight-cycle classes.
\end{theorem}
\begin{proof}
The value of a path is one precisely when every label is $n-1$. The finite graph criterion follows, and Lemma \ref{aff} gives eventual stability of these edges. For the second assertion use Theorem \ref{defect}. The prime number theorem in arithmetic progressions gives the densities.
\end{proof}
For the initial state $\one$ a sharper description is possible, valid at every prime. Put $P_A=\{v\ge0:|v|=1,Av\le\one\}$ and $S_A=\{0\}\cup\{j\ge1:jP_A\cap\Z^b\ne\varnothing\}$. A full first digit exists exactly when $p-1\in S_A$, and it can then be repeated. If $P_A$ is empty there are no such primes. Otherwise $D\in S_A$ by Cramer's rule. The image of this additive monoid modulo $D$ is the subgroup of multiples of $g=\gcd(S_A\setminus\{0\})$. Adding multiples of $D$ to a representative of each attained class proves that $S_A$ contains all sufficiently large multiples of $g$. Hence $\lce(\aI_p)=1$ eventually precisely when $p\equiv1\pmod g$, with density $1/\varphi(g)$. The integer $g$ is the positive generator of the projection onto the first coordinate of the lattice in the real span of $(1,v)$, $v\in P_A$: adding a sufficiently large multiple of an integral relative interior point of the cone over $P_A$ expresses every lattice point as a difference of two integral cone points. This answers \cite[Question~4.5]{FMMS} for $p\gg0$, and gives the criterion $p-1\in S_A$ at every prime. For $p=2$ the criterion says that $1\in S_A$, that is, some generator of $\aI$ is squarefree; this recovers \cite[Corollary~2.9]{FMMS} and its converse in characteristic two, noted after \cite[Question~4.5]{FMMS}.

For $(x^2y,y^2z,z^2x)$ the polytope $P_A$ consists of $(1/3,1/3,1/3)$. For $p=3k+2$, the first digit $(k,k,k)$ has weight $p-2$ (weight $p-1$ is impossible) and reaches the capped state $B$. All subsequent digits may be full. For $p=3$ a direct computation in the digit graph gives $\lce=2/3=1-1/p$. This proves the example in the introduction.
\section{Substitution and geometric applications}\label{sec:sub}
Let $U=k[y_1,\ldots,y_h]$ and $S=k[z_1,\ldots,z_N]$ over a perfect field $k$ of characteristic $p$. Give $S$ a positive grading and let $f_1,\ldots,f_h$ be a homogeneous regular sequence of positive degrees. The substitution $y_i\mapsto f_i$ is faithfully flat: homogeneous lifts of a basis of $S/(f_i)$ generate $S$ over $U$ by induction on degree, and the Hilbert series identity for regular sequences proves their independence.
\begin{theorem}\label{sub}
The zero fiber $S/(f_i)$ is $F$-pure at the origin if and only if $(JS)^{[1/q]}=J^{[1/q]}S$ for every ideal $J$ of $U$ and every $q=p^e$. Under these conditions both test ideals and generalized Frobenius powers commute with substitution, for every real nonnegative exponent.
\end{theorem}
\begin{proof}
Write $\mathfrak n=(z_i)$ and $I=(f_i)$. By Fedder's criterion \cite{Fed} and iteration of a splitting, $(f_1\cdots f_h)^{q-1}\notin\mathfrak n^{[q]}$ for every $q$. Here the colon identity $(I^{[q]}:I)=I^{[q]}+((f_1\cdots f_h)^{q-1})$ follows from the corresponding monomial identity by flatness. The map $U/(y_i^q)\to S/\mathfrak n^{[q]}$ is injective because its source is Artinian Gorenstein and the socle survives. Thus $F_*^e f^\alpha$, $0\le\alpha_i<q$, are independent modulo $\mathfrak n F_*^eS$. Extend them to a homogeneous basis modulo $\mathfrak n$ and lift; graded Nakayama, with grading divided by $q$, and freeness of rank $q^N$ give an $S$-basis. Substitution in a Frobenius basis expansion in $U$ now preserves its coefficients and adds only zeros. This proves the root identity. Conversely apply the identity to $J=((y_1\cdots y_h)^{p-1})$ and use Fedder's criterion. Ordinary and integral generalized powers commute with extension; taking roots and right limits proves the assertions for real exponents.
\end{proof}
\begin{corollary}\label{mult}
Over $\Q$, if the zero fiber is $F$-pure at infinitely many primes of regular reduction, then $\J_S((JS)^t)=\J_U(J^t)S$ for every nonzero $J$ and every $t\ge0$. At all sufficiently large such primes, simultaneous test ideal comparison for $J$ is equivalent to that for $JS$.
\end{corollary}
\begin{proof}
For fixed $t$, comparison of test and multiplier ideals at sufficiently large primes \cite{HY} and Theorem \ref{sub} give equality modulo infinitely many primes. Unequal rational ideals remain unequal at almost all primes by Gr\"obner basis specialization. For the simultaneous assertion, finitely many multiplier ideals occur on a bounded interval and Skoda's theorem \cite{Laz} reduces larger exponents to that interval. Spread out these finitely many models and use faithful flatness.
\end{proof}
Assume now that $f_1,\ldots,f_h$ are defined over $\Q$, and call a prime $p$ \emph{good} if the reductions $f_{1,p},\ldots,f_{h,p}$ form a regular sequence and the zero fiber $S_p/(f_{i,p})$ is $F$-pure at the origin. Assume that all sufficiently large primes are good. Put $I=\aI S$. At every sufficiently large good prime, test ideals of $I_p$ and multiplier ideals of $I$ have the common formula $(f^u:u+\one\in\operatorname{Int}(tP(\aI)))$ for $t>0$, by the monomial formulas and Corollary \ref{mult}. Theorem \ref{sub} also transfers the entire generalized filtration of $\aI$ to $I$; faithful flatness preserves distinct jumps. In particular the uniformity and defect statements apply to membership of the products $f^u$.
\begin{example}\label{ex:sing}
Let $S=\Q[z_1,\ldots,z_6]$ with the standard grading, $f_1=z_1z_2-z_3^2$ and $f_2=z_4z_5-z_6^2$. These form a regular sequence modulo every $p$, since they involve disjoint variables. For $p>2$, the monomial $(z_1z_2)^{(p-1)/2}z_3^{p-1}(z_4z_5)^{(p-1)/2}z_6^{p-1}$ occurs in $(f_1f_2)^{p-1}$ with coefficient $\binom{p-1}{(p-1)/2}^2\not\equiv0\pmod p$, so $(f_1f_2)^{p-1}\notin\mathfrak n^{[p]}$ and the zero fiber is $F$-pure by Fedder's criterion. Every odd prime is therefore good, although the zero fiber is singular at the origin. For any monomial ideal $\aI\subseteq\Q[y_1,y_2]$, the ideal $\aI S$ is not monomial, and the results above describe its generalized Frobenius powers, test ideals and multiplier ideals.
\end{example}
For diagonal ideals and $f_i=y_i$, the first assertion of the next theorem is \cite[Proposition~6.2]{HTWb} and the second is \cite[Theorem~6.4]{HTWb}; the proof below follows the argument of \cite[Proposition~6.2]{HTWb}, with the diagonal matrix replaced by $\widehat A$. When $f_1,\ldots,f_h$ are the variables, the comparison statement is due to Shibuta \cite[Theorem~1.1]{Shi} for all sufficiently large primes in a suitable progression; here the modulus is explicit and the $f_i$ may be more general.
\begin{theorem}\label{poly}
Suppose the columns of $A$ are affinely independent and $g=\sum_j f^{A_j}$. For every good prime $p\nmid D$ and $m\in\N$, $0\le t<1$,
\[\tau(g_p^{m+t})=g_p^m\aI_p^{[t]}S_p.\]
For all sufficiently large good primes $p\equiv1\pmod D$ this agrees with the reduction of $\J(g^{m+t})$ simultaneously for all exponents.
\end{theorem}
\begin{proof}
Write $G=\sum y^{A_j}$. In $G^l$, $l<q$, distinct exponent multiplicities of weight $l$ have distinct images $Ad$ modulo $q$, since a full-column minor of $\widehat A$ is invertible modulo $q$. Lucas' multinomial criterion identifies nonzero coefficients with carry-free vectors. Hence $(G^l)^{[1/q]}=\aI_p^{[l/q]}$. Apply Theorem \ref{sub}, right continuity, and the principal integer-part formula. On the residue class of $1$ modulo $D$, Theorem \ref{main} gives a fixed finite list of generators below one; comparison for each fixed exponent at infinitely many primes identifies the multiplier ideals, and the principal integer-part formula supplies simultaneous models.
\end{proof}
The same argument works with nonzero rational coefficients in $G$, after excluding primes dividing their numerators or denominators. No cancellation occurs because the residues are distinct. If the good primes are merely infinite, rather than cofinite, the comparison conclusion still holds provided infinitely many of them are congruent to $1$ modulo $D$.

For a fixed proper local ideal $J$ and an ideal $K$ with $K\subseteq\sqrt J$, write $\nu_K^J(q)=\max\{l:K_p^l\not\subseteq J_p^{[q]}\}$; the limits $\lim_q\nu_K^J(q)/q$ are the $F$-thresholds of \cite{MTW,HMTW}. For $K=(g)$ the formula is $\nu_K^J(q)=mq+\max\{L_e(u+\one;p):u\in\mathcal B,\ g^mf^u\notin J\}$, where $m=\max\{j:g^j\notin J\}$. This proves polynomiality of degree $e$ and rationality of the limit on each class. For $K=I$, put $J_0=(y^u:f^u\in J)$. If the $c$th power of every generator of $I$ belongs to $J$, the pigeonhole principle bounds the count by $bcq$. The roots up to this bound involve only exponents bounded by $bcB_i$; the finite membership tests specialize. Theorem \ref{sub} identifies the count with $\nu_{\aI}^{J_0}(q)$. The ordinary monomial count theorem of Budur, Musta\c{t}\u{a} and Saito \cite{BMS} gives eventual linearity in $q$ on residue classes (and thus polynomiality in $p$ at each fixed level, with a modulus independent of the level). The first jumps give the threshold comparison of \cite{MTW} for these families.
\section{The general comparison problem}
Let $K=(g_1,\ldots,g_m)$ be a nonzero proper ideal of $R=\Q[x_1,\ldots,x_n]_{(x)}$, and put $G=\sum w_jg_j$ with new indeterminates $w_1,\ldots,w_m$. Choose polynomial generators after clearing denominators and units.
\begin{lemma}\label{generic}
For $0<t<1$, $\J(G^t)=\J(K^t)R[w]$ and $\lct(G)=\min(1,\lct_0(K))$.
\end{lemma}
\begin{proof}
Take a log resolution $\pi:Y\to\mathbb A^n$ of the global ideal, with pullback $\mathcal O_Y(-F)$. On an open set where $F$ has equation $h$, write $\pi^*g_j=hs_j$ with the $s_j$ generating the unit ideal. Where $s_{j_0}$ is a unit, replace $w_{j_0}$ by $\sigma=\sum w_js_j$ as a relative coordinate. The divisor $E_\sigma=(\sigma=0)$ is smooth and transverse to every stratum of $F$ and the exceptional locus. Thus $\pi\times\mathrm{id}$ resolves $G$, with total divisor $F\times\mathbb A^m+E_\sigma$. Since $\lfloor tE_\sigma\rfloor=0$, the multiplier ideal formula and flat base change give the identity; localize at the origin in the $x$ variables. The threshold assertion follows since $\J(G^1)=(G)$.
\end{proof}
\begin{theorem}\label{compar}
For all sufficiently large primes, the identities $K_p^{[t]}=\J(K^t)_p$ for every $0<t<1$ are equivalent to $\tau(G_p^t)=\J(G^t)_p$ for every such $t$. Moreover $\lce(K_p)=\fpt(G_p)$.
\end{theorem}
\begin{proof}
Generic principalization \cite[Theorem~5.3]{HTW} identifies $\tau(G_p^t)$ with $K_p^{[t]}R_p[w]$ and gives the threshold identity. Lemma \ref{generic} specializes simultaneously since only finitely many multiplier ideals occur below one. Contract along the faithfully flat polynomial extension to obtain the equivalence.
\end{proof}
Consequently the weak ordinarity conjecture implies an affirmative answer to the comparison question \cite[Question~2]{HTW} for arbitrary ideals, by the theorem of Musta\c{t}\u{a} and Srinivas \cite{MS} (see also \cite{BST}). The reverse implication is not established here. Already for a smooth hypersurface $f=0$ of degree $n$ in $\mathbb P^{n-1}$, the comparison below one is equivalent to $\fpt_0(f_p)=1$, or to the nonvanishing modulo $p$ of the coefficient of $x_1^{p-1}\cdots x_n^{p-1}$ in $f^{p-1}$. This is the Hasse--Witt invariant on top coherent cohomology; for the behavior of $F$-pure thresholds and related volumes under reduction modulo primes, see \cite{TT-vol}. Unlike the monomial case, distinct multiplicity vectors may contribute to the same coefficient and cancel. The present method does not control such cancellation in general; for hypersurfaces whose Frobenius invariants exhibit nontrivial arithmetic of this kind, see \cite{Tru,TY}.

\end{document}